\documentclass[11pt]{amsart}
\usepackage[T1]{fontenc}
\usepackage{lmodern,microtype,amsmath,amssymb}
\usepackage[a4paper,margin=1.15in]{geometry}
\usepackage{tikz}
\usepackage[hidelinks]{hyperref}
\newtheorem{theorem}{Theorem}
\newtheorem{lemma}[theorem]{Lemma}
\hypersetup{pdfauthor={Yufeng Wang},pdftitle={The density Tur\'an problem for complete bipartite graphs and a counterexample to uniform star decomposition}}
\begin{document}
\raggedbottom
\clubpenalty=9000
\widowpenalty=9000
\displaywidowpenalty=9000
\emergencystretch=1.1em
\allowdisplaybreaks[1]
\thispagestyle{plain}
\newtheorem{corollary}[theorem]{Corollary}
\newcommand{\dc}{d_{\mathrm{crit}}}
\newcommand{\R}{\mathbb R}
\newcommand{\st}{d_{\mathrm{star}}}
\newcommand{\one}{\vec{1}}
\markboth{Yufeng Wang}{Two questions on the density Tur\'an problem}
\begin{center}
{\Large\bfseries The density Tur\'an problem for complete bipartite graphs\\ and a counterexample to uniform star decomposition\par}
\medskip
Yufeng Wang\par
\smallskip
{\small 15 December 2026}
\end{center}

\noindent\textbf{Abstract.}
How dense must the allowed pairs along each edge of a graph be to guarantee a simultaneous choice of one point per vertex class? We settle two conjectures of Csikv\'ari and Nagy on this density Tur\'an problem. For $K_{m,n}$ the critical density is $1-1/(m+n-1)$. If all edge densities meet this threshold, a strict improvement on any one edge forces a transversal. The proof uses a sharp selection theorem for nonnegative vectors. We also disprove the uniform star decomposition conjecture. For $d$ cycles of length $q$ sharing one vertex, with $L$ leaves at each other cycle vertex, we determine the critical density and show that it exceeds the increasing-path tree bound exactly when $L>4d(d-1)\cos^2(\pi/(q+2))$. This gives bipartite counterexamples of arbitrarily large girth.

\section{Two conjectures about transversals}\label{intro}

Imagine choosing one point from a central class and one from each of $n$ leaf classes. Each leaf rules out some central points entirely. If the forbidden pairs on each spoke have probability less than $1/n$, then each leaf rules out less than $1/n$ of the centre. A central point survives all $n$ tests, and the leaf choices are independent once it is fixed. At equality the centre can be partitioned into $n$ equal parts, with each leaf ruling out its own part.

This example raises two questions. What replaces the union bound when several central classes must make their choices together? And how far can one get on an arbitrary graph by combining obstructions of this kind along a tree?

\subsection{The density threshold}
Let $H$ be a finite connected simple graph with at least one edge. At each vertex $i$ put a finite probability space $(V_i,\mu_i)$ with positive point masses. For each edge $ij$ prescribe a set $E_{ij}\subseteq V_i\times V_j$ of allowed pairs. We call the classes and these relations a system. The \emph{density} of $ij$ is
\[
 p_{ij}=(\mu_i\times\mu_j)(E_{ij}).
\]
A \emph{transversal} chooses $v_i\in V_i$ for every $i$ so that $(v_i,v_j)\in E_{ij}$ on every edge. The critical density is
\[
 \dc(H)=\sup\bigl\{\,\min_{ij\in E(H)}p_{ij}:\ \text{the system has no transversal}\,\bigr\}.
\]
Rational approximation and replication give the same supremum for classes with equally weighted points. The opening example gives $\dc(K_{1,n})=1-1/n$.

\begin{theorem}\label{bip}
For $m,n\ge1$ we have
\[
 \dc(K_{m,n})=1-\frac1{m+n-1}.
\]
If all densities are at least this value and a transversal is absent, every density equals this value.
\end{theorem}
The formula answers Conjecture 5.16 of Csikv\'ari and Nagy \cite{CN}. The second assertion says that increasing even one density above the threshold suffices if all others meet it. In Section~\ref{bipsec} we choose all left representatives at once by controlling how much of each right class they exclude.

\subsection{What an ordering can miss}
An ordering $f$ of $V(H)$ is \emph{proper} if every nonempty prefix induces a connected subgraph. The vertices of its tree $T_f$ are the strictly $f$-increasing paths in $H$ from the first vertex, including the one-vertex path. Each child appends one vertex to its parent path. Write $\lambda$ for the largest eigenvalue of an adjacency matrix. Csikv\'ari and Nagy \cite[Corollary 5.5]{CN} obtained
\[
 \dc(H)\ge\st(H):=\max_f\left(1-\lambda(T_f)^{-2}\right).
\]
Their Uniform Star Decomposition Conjecture 5.8 asserts equality for every $H$. For $K_{m,n}$ they proved that every proper ordering gives $\lambda(T_f)=\sqrt{m+n-1}$ \cite[Theorem 5.14]{CN}. Thus their lower bound already gives $1-1/(m+n-1)$, and Conjecture 5.8 would imply Conjecture 5.16. The new step for $K_{m,n}$ is the matching upper bound, including the assertion at equality. For general targets we show that the uniform prediction fails. Csikv\'ari and Nagy had already disproved the nonuniform Conjecture 5.7, where separate edge requirements are allowed, using two triangles sharing a vertex \cite[Section 5.1]{CN}.

We use the same cut vertex in a different way. Attach leaves to reduce the mass available away from the centre. Each cycle can then block a different part of the centre, whereas an ordering must enter all but at most one cycle through the centre.

For integers $d\ge2$, $q\ge3$ and $L\ge0$, let $H_{d,q,L}$ consist of $d$ cycles of length $q$ sharing just one vertex $o$, with $L$ leaves attached to each of the $d(q-1)$ other cycle vertices. Call these other vertices \emph{outer} vertices.

The following path matrices specify the exact density. On one of the cycles give $o$ weight $c=1/d$ and each outer vertex mass $w(t)=1-Lt^2$. Think of $t^2$ as the missing density on an edge. Each leaf can exclude at most this much of its neighbour. For each cycle vertex $i$, \emph{split} $i$ by walking once around the cycle from $i$ back to $i$, keeping the two occurrences as distinct endpoints of a path. Let $D_i(t)$ be the diagonal matrix of the vertex weights in path order. Both endpoints receive the full weight of $i$. Reversing the walk does not change the determinant below. Put
\[
 B_i(t)=D_i(t)-tA(P_{q+1}),\qquad
 s_i=\min\{t>0:\det B_i(t)=0\},\qquad s=\min_i s_i .
\]
Here $A$ denotes the adjacency matrix and $P_{q+1}$ the path on $q+1$ vertices. We prove existence of these first singularities in Section~\ref{splitsec}.

\begin{theorem}\label{negative}
For $d\ge2$, $q\ge3$ and $L\ge0$, the critical density of $H_{d,q,L}$ is $1-s^2$. Moreover,
\begin{equation}\label{leaves}
 \dc(H_{d,q,L})>\st(H_{d,q,L})\quad\Longleftrightarrow\quad
 L>4d(d-1)\cos^2\!\frac{\pi}{q+2}.
\end{equation}
\end{theorem}

For two triangles, six leaves per outer vertex suffice. This gives a counterexample on $29$ vertices. For two squares, six leaves per outer vertex give equality and seven give a bipartite counterexample on $49$ vertices. Eight leaves work for every $q$ when $d=2$. Taking even $q$ gives bipartite counterexamples of arbitrarily large girth.

Section~\ref{splitsec} begins with a $45$-vertex example of density $15/16$ and proves the exact density formula. Section~\ref{compare} explains why the comparison with orderings changes precisely when $w(s)$ falls below $c$. Section~\ref{edgesec} considers a related problem in which each representative is an edge. The two main proofs can be read independently.

\clearpage
\section{Complete bipartite graphs}\label{bipsec}
\subsection{From forbidden sets to vectors}
A choice in one left class has $n$ costs, one for each right class. The $j$th cost is the fraction of the $j$th class it forbids. If the sum of the chosen vectors is below one in every coordinate, the union bound leaves a point in every right class. We scale these costs by $N=m+n-1$ so that each coordinate has mean at most one.

Fix $m,n\ge1$ and let $A_i$, $1\le i\le m$, be nonempty finite lists in $\R^n_{\ge0}$. Write $\one$ for the all-ones vector. Treat repetitions as separate entries. Suppose each list admits a probability distribution with mean at most $\one$ coordinatewise.

\begin{theorem}\label{rounding}
There are entries $a_i\in A_i$ with
\[
                 \sum_i a_i\le N\one .
\]
If any of the given means has a coordinate strictly below one, the entries can be chosen with every coordinate of the sum strictly below $N$.
\end{theorem}

The factor is sharp. Take $m-1$ lists containing just $\one$ and a final list of the $n$ vectors $n e_j$, with uniform probabilities. Every selection has maximum coordinate $N$. For $m=1$ the statement follows by averaging the sum of coordinates.

For instance, when $m=n=2$, the first list contributes $(1,1)$ and the second contributes either $(2,0)$ or $(0,2)$. The mean in each list is $(1,1)$, yet one coordinate of every sum is three.

\subsection{Balancing the largest coefficients}
Giving each list mass one would control an average but leave the rounding cost unevenly distributed. Instead take a vector $x$ in the simplex
\[
 \Delta=\{x\in\R^m_{\ge0}:\ \sum_i x_i=1\}.
\]
Write $a_{iv}$ for the entries of list $i$, indexed by $v$. Use variables $p_{iv},z_j\ge0$ and a free scalar $t$ subject to
\begin{equation}\label{LP}
 \sum_v p_{iv}=x_i,\qquad
 \sum_{i,v}p_{iv}a_{iv}+z=t\one .
\end{equation}
First minimise $t$, then maximise $\sum_j z_j$, then minimise the individual $p_{iv}$ in a fixed lexicographic order. The initial distributions scaled by $x_i$ show that $t\le1$ at optimum. Nonnegativity gives $0\le p_{iv}\le x_i$ and $0\le z_j\le t$. Restricting to $t\le1$ therefore gives a nonempty compact set on which every successive optimum is attained. The result is unique since $t,p$ determine $z$.

We will arrange for the largest coefficient in every list to be the same number $b$. At most $N$ positive coefficients will then force $b\ge1/N$. The free scalar in \eqref{LP} saves one dimension. The second ordering rule is needed to settle the strict assertion.

\begin{lemma}\label{balance}
For some $x$ in the interior of $\Delta$ relative to its affine hull, the solution of \eqref{LP} satisfies
\[
 \max_v p_{iv}=b\quad(1\le i\le m),\qquad
 |\{(i,v):p_{iv}>0\}|+|\{j:z_j>0\}|\le N .
\]
\end{lemma}
\begin{proof}
The support bound holds everywhere. The columns in \eqref{LP} corresponding to the positive $p_{iv}$ and $z_j$, together with the column of the free variable $t$, are linearly independent. Otherwise perturb in either direction along a dependence. One direction improves the first objective that changes. If no objective changes then $t,p$ and hence $z$ are unchanged. There are only $m+n$ equations.

The lexicographic solution is continuous. Along any convergent sequence of inputs, take a convergent subsequence of solutions using the bounds above. Its limit is feasible. If a better solution exists at the limiting input, the difference from the limit to that solution is a fixed improving direction in the kernel of the equation matrix. All constrained coordinates decreasing along it are positive at the limit. Thus one fixed sufficiently small positive step is feasible for every sufficiently late member of the subsequence. All the objectives are linear, so this same step preserves every earlier objective and improves the first one that changes, a contradiction. Uniqueness now gives continuity.

Set $b_i(x)=\max_v p_{iv}$. The closed sets where $b_i$ is largest cover the simplex. On any face the sets indexed by that face already cover it, since $b_i=0$ off its index set and some $b_i>0$. The Knaster--Kuratowski--Mazurkiewicz lemma gives a point common to all sets. All $b_i$ there are equal and positive, so $x_i\ge b_i>0$ for every $i$.
\end{proof}

\begin{proof}[Proof of Theorem~\ref{rounding}]
Choose any entry of coefficient $b$ in each list. Since $\sum p_{iv}=1$, we have $b\ge1/N$. Nonnegativity gives
\[
 b\sum_i a_i\le t\one-z\le\one .
\]
If there is no selection with all coordinates strictly below $N$, then $t=1$ and $b=1/N$. To sum to one, the $p_{iv}$ then need at least $N$ positive entries. This exhausts the support bound in Lemma~\ref{balance}, forcing all these entries to equal $1/N$ and $z=0$. Any strict coordinate in a given mean would give a feasible solution at $t=1$ with positive total slack, since all $x_i>0$. This contradicts the second objective.
\end{proof}

\subsection{Choosing the representatives}\label{choosing}
\begin{proof}[Proof of Theorem~\ref{bip}]
Denote the left classes by $A_i$ and the right classes by $B_j$. For each $v\in A_i$ write $D_j(v)$ for its forbidden set in $B_j$, with probability measure $\mu_j$ there. Form the list
\[
             a_{iv}=N\big(\mu_j(D_j(v))\big)_{j=1}^n .
\]
The original weights in class $A_i$ give mean coordinate $N$ times the missing density between $A_i$ and $B_j$. If every density is at least $1-1/N$ and any one is larger, Theorem~\ref{rounding} gives choices $v_i$ satisfying
\[
        \mu_j\left(\bigcup_i D_j(v_i)\right)
          \le \sum_i\mu_j(D_j(v_i))<1
          \quad\text{for every }j .
\]
Choose a remaining point in each $B_j$. There are no further constraints.

For attainment use one point in each of the first $m-1$ left classes. In each right class reserve $m-1$ separate pieces of weight $1/N$, one forbidden to each of these points. Give the last left class $n$ equally likely choices. Choice $j$ forbids just the entire residual piece of weight $n/N$ in $B_j$. Every pair has missing density $1/N$, and the last choice always rules out one right class.
\end{proof}

\smallskip
\noindent\textbf{A consequence of strictness.}
Every connected bipartite graph on $m+n$ vertices with the same bipartition and at least one edge satisfies
\[
 \dc(H)\le 1-\frac{1}{m+n-1},
\]
with equality only for $K_{m,n}$. Indeed give the absent pairs density one. Theorem~\ref{bip} already excludes a system attaining the bound for a proper spanning subgraph. To exclude a sequence approaching it, we use compactness. Fix all classes except $V_i$. To each of its points associate the vector of conditional allowed proportions in the neighbouring classes. The incident density vector is a convex combination of these vectors. By Carath\'eodory's theorem it can be preserved using at most $\deg_H(i)+1$ points. Restricting the support cannot create a transversal. Repeat for each class. Only finitely many patterns of allowed pairs remain, so along a subsequence all class sizes and the pattern are fixed and the weights converge in the product of the closed simplices. Densities are continuous in these weights. Each class retains total weight one. Dropping zero-weight points in the limit would give a system attaining the bound, a contradiction. This is the elementary version of the compression in \cite[Theorem 2.2]{CN}.

\subsection{What equality forces}
The same balancing argument gives information about near equality. We first control the coefficients in the linear program, then translate the equality case into a condition on every left vertex of an extremal system.

\begin{theorem}\label{rigidity}
Under the hypotheses of Theorem~\ref{rounding}, suppose every choice has maximum coordinate at least $N-\delta$ with $0\le\delta<1$. At any balanced solution supplied by Lemma~\ref{balance}, $z=0$, $t\ge1-\delta/N$, and exactly $N$ coefficients are positive. Each such coefficient lies in
\[
             \left[\frac{1-\delta}{N-\delta},\frac{1}{N-\delta}\right].
\]
If $\delta=0$ and the given distributions have full support, there is a unique probability vector $y\in\R^n$ with $y\cdot a_{iv}=1$ for all entries, and all coordinates of $y$ are positive.
\end{theorem}
\begin{proof}
Rounding at the largest coefficients gives $1\ge t\ge b(N-\delta)$. Thus $b\le1/(N-\delta)$ and $b\ge1/N$. Since $N-1$ such coefficients cannot sum to one, there are $N$, leaving no slack variable in the support. Each is at least $1-(N-1)/(N-\delta)$.

At $\delta=0$, the strict part of Theorem~\ref{rounding} forces each original mean to equal $\one$. Let $U$ be the span of all within-list differences. It meets the nonpositive orthant only at zero. Indeed start with the given distributions scaled by the positive balanced masses $x_i$. Every direction in $U$ can be realised by a small perturbation preserving these masses, since all entries carry positive weight. A nonzero nonpositive direction would give positive total slack at $t=1$, impossible by the second objective.

Strictly separate $U$ from the compact set $\{-p:p\ge0,\ \sum_j p_j=1\}$. Since $U$ is a subspace, the separating functional $y$ vanishes on it. Choose the sign so $y\cdot(-e_j)<0$ for every $j$, giving $y_j>0$. Normalise to sum one. The inner product with $y$ is constant within each list, and its average is $y\cdot\one=1$. Finally take the $N$ supported entries. Every list is represented because $x_i>0$. In each list subtract one supported reference entry from the other supported entries. The resulting $N-m=n-1$ differences are independent by column independence in Lemma~\ref{balance}. Indeed a dependence among the differences lifts to one among the supported columns, as subtraction cancels the list coordinates. Hence $U$ has codimension one. Every other solution to the inner-product equations belongs to $U^\perp=\R y$, and the condition that its coordinates sum to one makes it equal to $y$.
\end{proof}

For an extremal $K_{m,n}$ system, apply Theorem~\ref{rigidity} to the lists in Section~\ref{choosing}. Indeed if one choice had every sum below $N$, all right classes could be completed. Hence there is a unique way to give positive masses $y_j$ to the right classes, summing to one, so that \emph{every single left vertex} has total forbidden weight $1/N$. In symbols,
\[
            \sum_j y_j\mu_j(D_j(v))=1/N .
\]
Interchanging the sides gives the other set of class masses. This condition can be tested by linear equations. It does not require assuming the extremiser comes from any particular ordering.

The selection theorem uses the familiar support argument for linear systems that occurs in Shapley--Folkman proofs. Compare \cite{AB} for vector balancing in norms. Here entries need only be nonnegative with a bounded mean in each list. The free choice of list masses permits a common rounding coefficient.

\section{The exact density for cycles sharing a vertex}\label{splitsec}
\subsection{Two triangles with ten leaves at each outer vertex}\label{example}
We begin with a case in which all probabilities can be read off from sixteen points. The obstruction has two stages. The leaves first restrict the choices at the four outer vertices. Each triangle then prevents completion on half of the centre.

\begin{figure}[ht]
\centering
\begin{tikzpicture}[scale=.82]
\foreach \i in {-1,1}{
\draw[thick] (0,0)--(2*\i,1)--(2*\i,-1)--cycle;
\foreach \j in {-1,1}{
\foreach \r in {1,...,10}{
\draw[gray] (2*\i,\j)--({2*\i+\i*cos(12*\r-52)},{\j+\j*sin(12*\r-52)})
node[fill=white,draw=black,circle,inner sep=1.3pt]{};
}
\fill (2*\i,\j) circle (2.5pt);
}}
\fill (0,0) circle (2.5pt) node[above=3pt] {$o$};
\end{tikzpicture}

\caption{The $45$-vertex graph $H_{2,3,10}$ consists of two triangles sharing $o$, with ten leaves at each of the four outer vertices.}\label{figbow}
\end{figure}
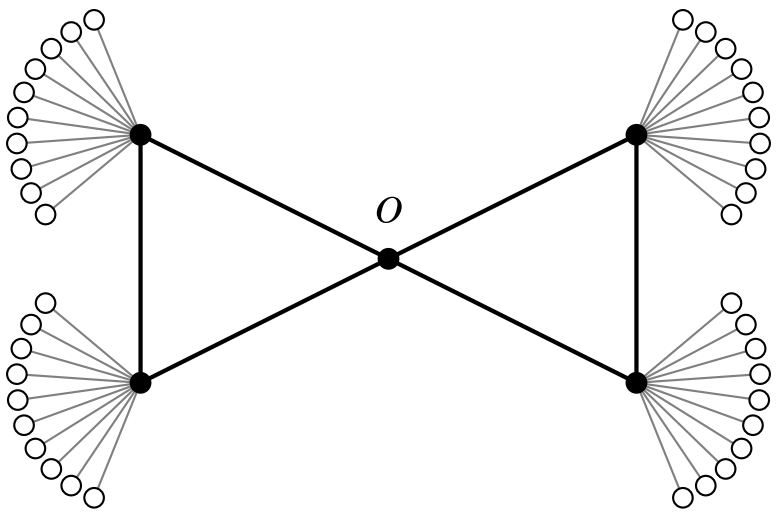

\noindent\textbf{Attaining $15/16$.} Use sixteen equally likely points per class. Assign eight points of the central class to each triangle, splitting the class in two. In each of the four outer classes reserve ten separate points, one for each of its leaves. Of the remaining six points label two red and four blue. Forbid exactly the following pairs.
\[
\begin{array}{lll}
\text{classes}&\text{forbidden rectangle}&\text{size}\\ \hline
\text{outer and attached leaf}&\text{reserved point by entire leaf}&1\cdot16\\
\text{centre and outer}&\text{assigned half by red}&8\cdot2\\
\text{two outers in one triangle}&\text{blue by blue}&4\cdot4
\end{array}
\]
Each of the $46$ constraints forbids $16$ of the $256$ pairs, so every density is $15/16$. Any central choice forces both outer choices in its triangle to be blue after respecting the leaves. This is impossible.

\noindent\textbf{Why $15/16$ is exact.}
Suppose all missing densities are strictly below $1/16$. Delete from each outer class the points with no possible representative in some attached leaf. More than $3/8$ of its mass survives.

Call a central point bad for a triangle if the two surviving classes cannot complete it. If bad points have mass at least $1/2$, restrict to them and the surviving outer classes and renormalise. The new missing densities are strictly below
\[
 \frac{1/16}{(1/2)(3/8)}=\frac13 \quad\text{on each spoke},
 \qquad \frac{1/16}{(3/8)^2}=\frac49 \quad\text{on the outer edge}.
\] By the tripartite triangle theorem \cite{BSTT}, a triangle exists if for each ordering of the three densities $a,b,c$ one has $ab+c>1$. Here
\[
 (2/3)^2+5/9=1,\qquad (2/3)(5/9)+2/3>1.
\]
The strict hypotheses therefore force a triangle, contradicting badness. Each bad set has mass less than half, and outside their union both triangles and then every leaf can be completed.

This argument uses the same cut-vertex principle as \cite[Lemma 5.11]{CN}. The pendant vertices change the effective class weights while keeping every original density requirement identical. We next generalise the two steps. A singular path matrix supplies the forbidden rectangles. Positive definiteness then rules out a larger density.

\subsection{Opening a cycle at a vertex}\label{open}
\begin{figure}[ht]
\centering
\begin{tikzpicture}[thick,pt/.style={circle,draw,fill=white,inner sep=1pt,minimum size=17pt}]
\draw (0,1.12)--(-.93,-.62)--(.93,-.62)--cycle;
\node[pt,fill=black!14] at (0,1.12) {$o$};
\node[pt] at (-.93,-.62) {$a$};
\node[pt] at (.93,-.62) {$b$};
\foreach \y/\lab in {1.12/o,-.62/a}{
\node[anchor=east,font=\small] at (3.95,\y) {split at $\lab$};
\draw (4.6,\y)--(9.4,\y);
}
\foreach \x/\v/\w in {4.6/o/c,6.2/a/w,7.8/b/w,9.4/o/c}{
\node[pt] at (\x,1.12) {$\v$};
\node[font=\small] at (\x,.51) {$\w$};}
\foreach \x/\v/\w in {4.6/a/w,6.2/b/w,7.8/o/c,9.4/a/w}{
\node[pt] at (\x,-.62) {$\v$};
\node[font=\small] at (\x,-1.23) {$\w$};}
\foreach \x/\y in {4.6/1.12,9.4/1.12,7.8/-.62}
\node[pt,fill=black!14] at (\x,\y) {$o$};
\end{tikzpicture}
\caption{Two ways to split a triangle. Entries below each path give the diagonal of $D_i(s)$, with $w=w(s)$. Both endpoints represent a single class whose mass appears twice in the matrix.}\label{figsplit}
\end{figure}
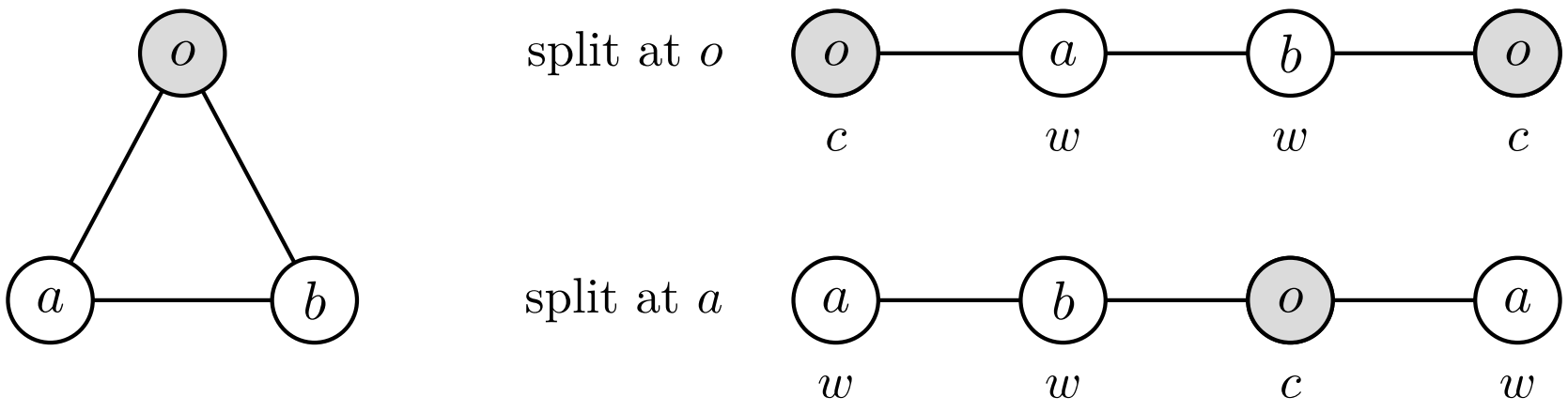

Recall the matrices $B_i(t)$ from Section~\ref{intro}. For example, splitting the centre gives
\[
 B_o(t)=\operatorname{diag}(c,w(t),\ldots,w(t),c)-tA(P_{q+1}).
\]
We abbreviate $w=w(s)$ and $Q_i=B_i(s)$. Figure~\ref{figsplit} illustrates the difference between a central and an outer split.

While $w(t)>0$, write
\[
 M_i(t)=tD_i(t)^{-1/2}A(P_{q+1})D_i(t)^{-1/2},\qquad
 B_i(t)=D_i(t)^{1/2}(I-M_i(t))D_i(t)^{1/2}.
\]
For $t>0$ the symmetric matrix $M_i(t)$ is nonnegative and irreducible. Its entries on path edges increase strictly with $t$. By Perron--Frobenius its spectral radius increases strictly from zero. For $L>0$ an entry tends to infinity as $t$ approaches $1/\sqrt L$ from below. For $L=0$ the edge entries grow linearly without bound. In either case the spectral radius crosses one, giving the first singularity $s_i$ with all diagonal masses still positive.

At $s=\min_i s_i$ every $Q_i$ is positive semidefinite and at least one is singular. Each singular $Q_i$ has a one-dimensional kernel spanned by a positive vector. In particular, every proper principal submatrix of every $Q_i$ is positive definite. Otherwise a nonzero vector of zero quadratic form on that submatrix would extend by zeros to a kernel vector without full support.

\subsection{A construction from a null vector}\label{construction}
Choose $i$ with $s_i=s$ and a positive vector $h$ with $Q_i h=0$. For each path vertex $u$ of diagonal mass $b_u$ create one piece for each neighbour $v$. Label this piece by the arrow $u\to v$ and give it mass $s h_v/h_u$. The two identities
\[
 \sum_{v\sim u}s\frac{h_v}{h_u}=b_u,\qquad
 \left(s\frac{h_v}{h_u}\right)\left(s\frac{h_u}{h_v}\right)=s^2
\]
explain the construction. The first is the null equation. The second says that forbidding pairs of reciprocal arrows costs exactly $s^2$ on each edge. Choosing a piece everywhere would give one outgoing arrow at each vertex. Following arrows would produce a directed cycle, which in a tree must be a reciprocal pair.

Now identify the two endpoints. Each endpoint has just one piece, so we use the \emph{same} class of mass $b_i$ for both, with the corresponding constraint on each incident edge. Any feasible choice on the cycle would lift to the path.

Give each cycle its own part of mass $c=1/d$ at the centre. Within this part and the outer classes of mass $w$ use the construction just described. If the centre is internal to the path, its part is divided between the two outgoing arrows. Restore each outer class to mass one by adding $L$ pieces of mass $s^2$, each forbidden to an entire leaf. Allow all unspecified pairs. Whichever central point we choose, its cycle cannot be completed. Thus
\[
                  \dc(H_{d,q,L})\ge 1-s^2 .
\]

For $d=2$ and $q=3$, eliminate the two endpoints of $B_o(t)$. The two remaining diagonal entries are $1-(L+2)t^2$ and the off-diagonal is $-t$. Thus $(L+2)s_o^2+s_o=1$. For $L=10$ this gives $s_o=1/4$ with positive null vector $(1,2,2,1)$ on the full path. The two arrows at each outer vertex therefore have masses $1/8$ and $1/4$, exactly the red and blue portions in Section~\ref{example}. For $L=6$ it gives $s_o=(\sqrt{33}-1)/16$. Section~\ref{compare} shows that in both cases $s_o=s$.

\subsection{From a path back to a cycle}
We need the converse in a strict form. Here the class masses need not sum to one individually. The \emph{missing weight} of an edge is the sum of the products of the point masses over forbidden pairs, before normalisation.

\begin{lemma}\label{pathtest}
Consider classes of masses $a_1,\ldots,a_k$ on a path, with missing weights $C_j$ between consecutive classes $j,j+1$. If the tridiagonal matrix with diagonal $a_j$ and off-diagonals $-\sqrt{C_j}$ is positive definite, the path has a transversal.
\end{lemma}
\begin{proof}
Let $r_j$ be the mass reachable in class $j$ by a compatible choice starting in class one. Then $r_1=a_1$. Every unreachable point in class $j+1$ is forbidden to every reachable point in class $j$. Thus
\[
 r_j(a_{j+1}-r_{j+1})\le C_j.
\]
The successive pivots in elimination are $p_1=a_1$ and $p_{j+1}=a_{j+1}-C_j/p_j$. Positive definiteness makes all pivots positive. Induction gives $r_j\ge p_j$, so in particular the last class is reached.
\end{proof}

If one class on a cycle is a singleton we may split it and apply Lemma~\ref{pathtest}. The two endpoint choices necessarily agree. The following reduction explains why this special case suffices for the longer cycles. A proof in the range we use appears in Appendix~\ref{reduction}.

\begin{lemma}\label{cycle}
On a cycle with every prescribed density above $1/2$, a system without a transversal can be replaced by one without a transversal having a singleton class, with no density smaller.
\end{lemma}

\subsection{The upper bound}
\begin{proof}[Proof of the density formula in Theorem~\ref{negative}]
Suppose all missing densities are strictly below $s^2$. Delete outer points that cannot be extended to some attached leaf. Each leaf removes mass less than $s^2$, so every outer class retains mass at least $w=1-Ls^2$.

Fix one cycle. A central point is bad if it cannot be extended around this cycle using the surviving points. Suppose its bad set has mass at least $c$. Restrict to this set at the centre and to the surviving classes elsewhere. Scale the class masses down proportionally to $c,w,\ldots,w$. The cycle has no transversal, and each missing weight is still strictly below $s^2$.

\smallskip
\noindent\emph{A common matrix test.}
For any split $i$, replace the off-diagonals $-s$ of $Q_i$ by $-\sqrt{C_j}$ using the current missing weights. The resulting matrix is positive definite. Indeed, after scaling the diagonal to one, the nonnegative matrix subtracted from $I$ is bounded entrywise by $\alpha M_i(s)$, where $\alpha=\max_j\sqrt{C_j}/s<1$. Its spectral radius is therefore less than one. This remains true if we reduce any missing weights further.

\smallskip
\noindent\emph{Cycles of length at least four.}
To apply Lemma~\ref{cycle} we check its density hypothesis. Three consecutive inner positions of $Q_o$ have diagonals $(w,w,w)$. Splitting at a vertex at distance two from the centre gives three consecutive positions with diagonals $(w,c,w)$. Here the two submatrices are taken from the original $Q_i$, with off-diagonals $-s$. Both are proper principal submatrices even for $q=4$. By the full-support kernel argument in Section~\ref{open}, they are positive definite. Thus
\[
               w(w^2-2s^2)>0,\qquad w(cw-2s^2)>0 .
\]
Thus $s^2$ is below half the mass product on each edge. Normalise each class to one and apply Lemma~\ref{cycle}. Restore the masses $c,w,\ldots,w$ afterwards. No missing weight has increased. Split the singleton class and apply the common matrix test and Lemma~\ref{pathtest}. The resulting transversal contradicts the reduction.

\smallskip
\noindent\emph{Triangles.}
After diagonal scaling to one, let the three consecutive allowed densities be $a,b,e$. The off-diagonals of the four-vertex path are $-\sqrt{1-a},-\sqrt{1-b},-\sqrt{1-e}$. Expanding the determinant gives
\[
 1-(1-a)-(1-b)-(1-e)+(1-a)(1-e)=ae+b-1.
\]
All three choices of the middle edge give positive determinants. Hence the tripartite triangle theorem \cite{BSTT} gives a transversal here as well.

In either case the bad set has mass less than $c$. The $d$ bad sets together have mass less than $dc=1$. A central point outside their union extends independently around all cycles and then to all leaves. This proves the upper bound.
\end{proof}

\section{When the increasing-path tree bound is strict}\label{compare}
The density calculation allowed us to split any vertex in each cycle. In a tree of increasing paths the vertex that splits is the sink of the oriented cycle. A cycle entered at $o$ cannot have $o$ as its sink. We now determine exactly when this restriction costs something.

\subsection{Which split is singular?}
Write $\Lambda=2\cos(\pi/(q+2))$ for the spectral radius of the path on $q+1$ vertices, as seen from the positive vector with entries $\sin(j\pi/(q+2))$, $1\le j\le q+1$. If $L>0$, set $t_0=\sqrt{(1-c)/L}$. At $t_0$ all split diagonals are $c$, so the scaled spectral radius is $t_0\Lambda/c$ for every split. By monotonicity $s>t_0$ exactly when $L>d(d-1)\Lambda^2$. Thus
\[
 w<c\quad\Longleftrightarrow\quad L>d(d-1)\Lambda^2,
\]
also for $L=0$, when $w=1$. From now on freeze the diagonals at $c,w$.

\begin{lemma}\label{path}
If $w<c$, only $Q_o$ is singular, and increasing the central diagonal (both copies if split) makes every path positive definite. If $w\ge c$, there is a singular $Q_i$ with $i\ne o$.
\end{lemma}
\begin{proof}
Denote the cycle by $C$ and write $b_o=c$, $b_v=w$ for $v\ne o$. For each subgraph $F$ of $C$, let
\[
 M(F)=\sum_D(-s^2)^{|D|}\prod_{v\in V(F)\ \mathrm{unmatched\ by}\ D} b_v ,
\]
where $D$ ranges over matchings of $F$ and $M(\varnothing)=1$. On paths this is the determinant with diagonal $b_v$ and off-diagonals $-s$, by expansion. For the closed neighbourhood $N_C[i]$ we have
\begin{equation}\label{correction}
 \frac{\det Q_i}{b_i}=M(C)+\frac{s^4}{b_i}M(C-N_C[i]).
\end{equation}
Indeed, matchings using at most one split endpoint correspond to cycle matchings, with one extra unmatched copy of $i$. Matchings using both endpoints contain both end edges and leave a path on $q-3$ vertices. This proves \eqref{correction}, also for $q=3$ when the remaining path is empty.

Suppose $w<c$. For $i=o$ the remaining path has diagonal $w$ throughout. Its matrix is positive definite when nonempty, being a proper principal submatrix of $Q_o$. For $i\ne o$ at most one diagonal changes, from $w$ to $c$. This cannot decrease the determinant, since the cofactor of that diagonal is a positive principal minor. Thus the correction term in \eqref{correction} is strictly larger for $i\ne o$, owing to the smaller denominator $w$. As $\det Q_o\ge0$, all noncentral splits are positive definite. Some split is singular, so it must be $Q_o$. Its kernel vector has full support. Raising both central diagonals therefore makes it positive definite as well.

Suppose $w\ge c$. Compare $o$ with a neighbour $i$ of $o$. In both corrections the remaining path has constant diagonal $w$ and positive determinant, with the empty determinant taken as one. Since $b_i\ge b_o$, the correction for $i$ is at most that for $o$. If $Q_o$ is singular, then $\det Q_i\le0$ and positive semidefiniteness forces equality. Otherwise a noncentral split already attains the minimum.
\end{proof}

\subsection{How an ordering chooses its splits}
\begin{proof}[Proof of the comparison in Theorem~\ref{negative}]
Suppose $w<c$. We show $I-s A(T_f)$ is positive definite for every proper ordering. Orient each edge of $H_{d,q,L}$ from the earlier endpoint to the later one. The orientation is acyclic with unique source the first vertex. Every vertex is reachable from it. If the source is a leaf, its neighbour must be second. Interchanging the first two vertices leaves the unrooted path tree unchanged, since the original root simply becomes a pendant vertex. Thus we can start at a cycle vertex.

Every attached leaf is later than its neighbour. Eliminating one pendant copy with unit diagonal subtracts $(-s)^2/1=s^2$ from the diagonal of its neighbour. After eliminating all pendant copies, each outer copy has diagonal $w=1-Ls^2$. The central diagonal stays one.

On the cycle containing the source, the source is the only local source, since reaching any other vertex there from outside would require revisiting $o$. In every other cycle $o$ is the unique local source. If the global source is $o$, designate any cycle as the first. All cycles then start at $o$. The indegrees within a cycle sum to its length, so the numbers of vertices of indegree zero and two are equal. Each oriented cycle therefore has exactly one sink. Its two directed arcs to that sink appear in the path tree as a path with the sink split into its two endpoints.

Number the other cycles $k=2,\ldots,d$, and write $z_k$ for the sink of cycle $k$. We have $z_k\ne o$. At each occurrence of $o$ on the first path, the tree contains a fresh copy of the path of cycle $k$ split at $z_k$. Indeed an increasing path can enter that cycle only through $o$ and cannot subsequently leave it.

Give the attachment vertex diagonal $c$ for the moment. Section~\ref{open} gives $Q_{z_k}\succeq0$, and Lemma~\ref{path} gives nonsingularity since $z_k\ne o$. Thus $Q_{z_k}$ is positive definite. With the centre first, write
\[
 Q_{z_k}=\begin{pmatrix} c&r_k^{\mathsf T}\\ r_k&U_k\end{pmatrix},
 \qquad \delta_k=r_k^{\mathsf T}U_k^{-1}r_k .
\]
The principal block $U_k$ and its Schur complement $c-\delta_k$ are positive definite. In particular $\delta_k<c$. Replacing $c$ by the actual diagonal of the attachment changes neither $U_k$ nor $r_k$. Eliminating the noncentral vertices thus subtracts exactly $\delta_k$ from that diagonal.

If $o$ is the sink of the first cycle, it occurs twice, and we perform the same eliminations at both copies. Since $d\ge2$, there is at least one term in the sum below. At every central copy on the first path the remaining diagonal is
\[
 1-\sum_{k=2}^d\delta_k>1-(d-1)c=c .
\]
By the first case of Lemma~\ref{path} the reduced matrix is positive definite, and all eliminations used positive definite blocks. Thus $\lambda(T_f)<1/s$. There are finitely many orders, giving
\[
             \st(H_{d,q,L})<1-s^2= \dc(H_{d,q,L}).
\]
\smallskip
\noindent\emph{An ordering attaining equality.} For $w\ge c$ choose a singular noncentral split from Lemma~\ref{path}. Start at $o$ and orient both arcs of each cycle from $o$ to the corresponding split vertex, with all leaves last. A topological order is proper, since every other vertex has a predecessor. After leaf elimination the resulting quadratic form is the sum of the $d$ split-path quadratic forms with their central coordinate identified, since $dc=1$. Each summand is positive semidefinite by Section~\ref{open}. For the chosen singular split that section also supplies a positive null vector. Scale each such vector to value one at the common coordinate. Together these vectors give a nonzero vector on which every summand vanishes. Reversing the leaf eliminations amounts to adjoining positive pivots and applying a congruence. Thus $I-sA(T_f)$ is positive semidefinite and singular, giving $\lambda(T_f)=1/s$. Hence $\st(H_{d,q,L})\ge1-s^2$. The bound $\st\le\dc$ and the density formula proved in Section~\ref{splitsec} give equality. Substituting $\Lambda=2\cos(\pi/(q+2))$ gives \eqref{leaves}.
\end{proof}

\section{Choosing an edge in each class}\label{edgesec}
\subsection{Complete bipartite constraints}\label{edgebip}
We return to the setting of Theorem~\ref{bip}, with $N=m+n-1$. Throughout this section every class carries a finite simple internal graph with at least one edge. Choose one such edge per class, requiring all four pairs across each left-right constraint. Call two such edges \emph{compatible} if all four crossing pairs are allowed. We use ordinary vertex counts in this section. Write $d_i$ for the minimum vertex cover size in left class $i$, $e_j$ for the analogous size on the right and $C_{ij}$ for the number of forbidden crossing pairs.

\begin{corollary}\label{edges}
If $2N C_{ij}\le d_i e_j$ for all $i,j$, a selection exists. The common bound $1/(2N)$ on $C_{ij}/(d_i e_j)$ cannot increase.
\end{corollary}
\begin{proof}
In any finite graph with vertex cover number $d>0$, there is a distribution on the edges for which every vertex has load (probability of being an endpoint) strictly below $2/d$. Indeed, in a fractional vertex cover the weights are nonnegative and the two endpoint weights of each edge sum to at least one. The vertices of weight at least $1/2$ form a cover, so the total weight is at least $d/2$. Equality would force exactly $d$ positive coordinates, all $1/2$. Every edge would have both ends among them, so dropping one still leaves a cover. By linear programming duality a fractional matching has value strictly greater than $d/2$. Normalising its weights gives the desired distribution, since the fractional matching weight incident with each vertex is at most one.

Use these distributions on the left. An edge in class $i$ gives a vector whose $j$th coordinate is $N/e_j$ times the number of points it forbids in right class $j$. If $C_{ij}>0$, summing the load bound over the forbidden pairs shows that the mean of this coordinate is strictly below
\[
                  \frac{N}{e_j}\,\frac{2C_{ij}}{d_i}\le1 .
\]
For $C_{ij}=0$ the mean is zero. Theorem~\ref{rounding} leaves fewer than $e_j$ forbidden points in each right class, so some internal edge survives.

For sharpness we give a replacement construction that also works when the constraint graph has odd cycles. Start with any rational system without a transversal and replicate points so that each class consists of $r$ equally weighted points. Write $\eta_{ij}$ for its missing densities.

Replace each point by a block of $k$ vertices. Use the spherical construction of Bollob\'as and Erd\H{o}s as described in \cite[Section 8, Theorem 8.1 and its proof]{FLZ}. Use one common partition of the sphere into $k$ cells, taking one representative per cell for each block. Distinct blocks may use distinct representatives. Within each block use the internal distance rule, and put no edges between blocks of the same class. Across classes, join blocks completely for allowed point pairs and use the geometric crossing rule for forbidden point pairs.

Here are the estimates needed from that construction. In its notation take $\epsilon=h^{-1/4}$, let $h$ tend to infinity, and take $2k$ sufficiently large for each $h$. For any two blocks with the geometric crossing rule, the combined graph is $K_4$-free, has independence number $o(k)$ and minimum degree at least $(1/2-o(1))k$. These estimates hold for arbitrary choices of representatives in the cells. The two-block estimate also bounds the independence number of any single block by $o(k)$, by pairing it with an auxiliary block if necessary. Each block is triangle-free, so each internal neighbourhood is independent and has size $o(k)$. Consequently every geometric crossing pair has density at least $1/2-o(1)$. The cover number in each class is $rk-o(rk)$, since its independence number is $o(rk)$.

Two internal edges in blocks joined by the geometric rule cannot be completely joined, as that would give a $K_4$. A compatible selection would thus project to a transversal of the original system. On the other hand,
\[
 C_{ij}\le \eta_{ij}r^2k^2(1/2+o(1)).
\]
For the example in Theorem~\ref{bip} we have $\eta_{ij}=1/N$ on every edge. Hence $C_{ij}/(d_i e_j)\le 1/(2N)+o(1)$, as required.
\end{proof}

\subsection{Cactus constraints}
Now let the constraint graph $H$ be arbitrary. Write $d_i>0$ for the internal vertex cover numbers and $C_{ij}$ for the crossing forbidden counts. A cactus is a connected graph obtained by gluing cycles and single edges at cut vertices.
\begin{theorem}\label{cactus}
For any cactus $H$ with at least one edge, internal edges can be chosen compatibly whenever
\[
 \frac{2C_{ij}}{d_i d_j}\le 1-\dc(H)\qquad(ij\in E(H)).
\]
The common upper bound cannot increase.
\end{theorem}

We prove the following conversion. From a failed selection build an ordinary system without a transversal, with missing probabilities strictly below $2C_{ij}/(d_i d_j)$ wherever $C_{ij}>0$ and zero elsewhere. Indeed $\dc(H)\le1-1/|E(H)|<1$ by the union bound. Under the proposed hypothesis the converted system would therefore have every allowed density strictly above $\dc(H)$, a contradiction.

For sharpness take a sequence of finite systems without transversals whose minimum densities tend to $\dc(H)$. All point weights are positive by convention. Approximate them by positive rationals summing to one in each class, keeping the allowed pairs fixed and changing each density in the $j$th system by at most $1/j$. For each such system apply the block construction of Section~\ref{edgebip}, taking the block size sufficiently large before passing to the next system. It gives failed selections with $\max_{ij}2C_{ij}/(d_i d_j)\le1-\dc(H)+o(1)$.

\subsection{A distribution from vertex covers}\label{tailbound}
The difficulty on a cycle is to keep track of which initial edges can still reach a given edge. We encode the size of such a family by its covering number. Write $\tau(\mathcal A)$ for the minimum number of vertices hitting an edge family. For a score $f$ on the edges of class $i$ use the random variable $X$ given by
\[
 \Pr(X\ge t)=\tau(\{f\ge t\})/d_i .
\]
This defines a finite law since the tails are nested. Also $\Pr(X<t)\le\tau(\{f<t\})/d_i$ by subadditivity.

Suppose $g$ is nonnegative and nondecreasing and $g(f(uv))\le h_u+h_v$ for nonnegative charges. Then
\[
 d_i\,\mathbb E g(X)\le 2\sum_v h_v .
\]
Indeed, by monotonicity, $\{A:g(f(A))\ge t\}$ is an upper level set of $f$, possibly empty. Vertices charged at least $t/2$ hit every edge in this set. Hence
\[
 d_i\Pr(g(X)\ge t)\le \tau(\{A:g(f(A))\ge t\})
                 \le |\{v:h_v\ge t/2\}|.
\]
Integration over $t>0$ proves the estimate. The inequality is strict if $h_*=\max h_v>0$. Indeed let $M$ be the vertices charged $h_*$ and let $h'$ be the largest remaining charge, or zero if there is none. For $h_*+h'<t<2h_*$ the vertices charged at least $t/2$ form exactly $M$, while every qualifying edge has both ends in $M$. Since the internal graph has no loops, deleting any one vertex from $M$ still leaves a cover of these edges. This saves at least one throughout an interval of positive length. The proof also works with strict tails, and only needs an upper bound on the tail probabilities.

\subsection{Proof for cacti}
\begin{proof}[Proof of Theorem~\ref{cactus}]
\emph{One cycle.} Suppose no compatible selection exists. For classes $1,\ldots,q$ in order, let $\mathcal R_i(A)$ be the family of edges of class one from which a compatible path of choices reaches edge $A$ in class $i$. For $2\le i\le q$ give $A$ score
\[
              f_i(A)=\tau(\mathcal R_i(A))/d_1.
\]
Construct independent scores $X_i$ for $i\ge2$ using the upper-tail law of Section~\ref{tailbound}. Take $X_1$ uniform on $[0,1]$. For ordinary representatives use the values of these variables, requiring
\[
              X_1\le X_2\le\cdots\le X_q<X_1 .
\]
This is impossible. Replace the uniform variable by the midpoints of the intervals cut out by the other supports, weighted by interval lengths. The comparisons with every fixed support point have the same probabilities, since the cut points have zero uniform mass. Thus all crossing densities are unchanged.

For $2\le i<q$, compatible $A,B$ in classes $i,i+1$ have $f_i(A)\le f_{i+1}(B)$ by inclusion. Thus the vertices forbidden by $A$ hit all edges with score strictly below $f_i(A)$ in the next class. Charge each vertex in class $i$ its forbidden degree into class $i+1$. The estimate in Section~\ref{tailbound} with $g(u)=d_{i+1}\Pr(X_{i+1}<u)$ gives
\[
 d_i d_{i+1}\Pr(X_i>X_{i+1})\le2C_{i,i+1}.
\]

The inequality is strict whenever the forbidden count is positive, by the strict part of the charge estimate.

\smallskip
\noindent\emph{The closing and opening pairs.}
For any edge $A$ in class $q$, every initial edge in $\mathcal R_q(A)$ must conflict with $A$, or we could close the cycle. The vertices forbidden by $A$ in class one therefore hit $\mathcal R_q(A)$. Using forbidden degrees into class one as charges gives $g(f_q(A))\le h_u+h_v$ for $A=uv$ and $g(x)=d_1x$. Conditioning on $X_q$ gives
\[
 d_qd_1\Pr(X_q\ge X_1)=d_qd_1\mathbb E X_q\le 2C_{q1}.
\]

For an edge $A=uv$ in class two, the vertices it forbids in class one hit every edge \emph{outside} $\mathcal R_2(A)$. By subadditivity their number is at least $d_1-\tau(\mathcal R_2(A))$. Hence $h_u+h_v\ge d_1(1-f_2(A))$ for the forbidden degrees into class one. This time the score is reversed. Use
\[
 \Pr(1-X_2>t)\le \tau(\{A:1-f_2(A)>t\})/d_2
\]
and integrate the strict tails as in Section~\ref{tailbound}. It follows that
\[
 d_1d_2\Pr(X_1>X_2)=d_1d_2\mathbb E(1-X_2)\le 2C_{12}.
\]
Both estimates are strict for positive forbidden counts.

\smallskip
\noindent\emph{Bridges and cut vertices.} For one bridge failure implies $2C_{12}>d_1d_2$ by Corollary~\ref{edges}, so forbid everything. For the induction step, write the cactus as two smaller cacti sharing only a cut vertex. Every edge in the cut class must fail to extend on at least one side. Assign each of these edges to a side on which it cannot extend, breaking ties arbitrarily. The two resulting families have hitting numbers whose sum is at least the original cover number. On each side with a nonempty family retain just that family as the internal edges of the cut class. Keep all its vertices and all crossing relations, so that the forbidden counts are unchanged. Selection still fails there, so induction applies.

Take the disjoint union of the resulting cut classes, weighting its parts in proportion to their hitting numbers and declaring all incident pairs from each component of the mixture to the opposite side allowed. If a family is empty, use the other cut class alone. Give each remaining class on the unused side one point of weight one and allow every pair on that side. Each point in the mixture still fails to extend on its own side. If the hitting numbers are $a,b$, a bound with denominator $a$ gets multiplied by $a/(a+b)$, giving denominator $a+b$ as required. Nonincident bounds on each active side are unchanged.\qedhere
\end{proof}

\appendix
\section{The singleton reduction for cycles}\label{reduction}
For completeness we give a proof in the range needed for the exact value. The cycle reduction goes back to \cite[Section 4]{N}. See \cite[Theorem 5.10]{CN} for the general statement with different densities.

\begin{proof}[Proof of Lemma~\ref{cycle}]
Choose a system of minimum total order subject to these bounds and avoidance. Each class has size at most two. To see this, hold the other classes fixed and associate to each point the pair of its conditional densities towards the two neighbouring classes. The two incident densities form a convex combination of these pairs. From that combination move in direction $(1,1)$ as far as the convex hull allows, possibly by zero. The resulting boundary point is a convex combination of at most two of the given pairs. Shrinking the support cannot create a transversal, so minimality proves the claim.

Suppose every class has two points. Each strictly favours one neighbour and the other point strictly favours the opposite neighbour, since domination permits deletion. Call the point better towards the next class $R$ and the other $L$. Read a pair of states in the forward cyclic direction. A crossing relation has one, two or three allowed cells, since a complete relation gives equal conditional densities. Two allowed cells must form a matching since identical rows or columns would contradict strict preferences. If the matched points have masses $p,r$ on one allowed pair and $1-p,1-r$ on the other, then
\[
 pr+(1-p)(1-r)-\tfrac12=2(p-\tfrac12)(r-\tfrac12)>0.
\]
Relabel the two matched pairs so that $p>1/2$. Then $r>1/2$ as well. The heavier point on the left has conditional density $r>1-r$ towards this edge, and the heavier point on the right has conditional density $p>1-p$. They are therefore $R$ on the left and $L$ on the right. Two matchings cannot be consecutive, since the heavier point of the shared class cannot be both $L$ and $R$. For a single allowed cell its row and column must both be preferred. For a single forbidden cell both must be disfavoured. In forward cyclic order the possibilities are
\[
\begin{array}{cll}
 \text{Number of allowed cells}&\text{Allowed pairs}&\text{Effect}\\ \hline
 1&RL&\text{both states forced}\\
 2&RL,\ LR&\text{state switches}\\
 3&LL,\ RR,\ RL&\text{only }LR\text{ forbidden}.
\end{array}
\]

If there are no single-cell relations, choose $L$ everywhere except at the right endpoints of matchings, where we choose $R$. Since matchings are never consecutive, each matching sees $LR$. A three-cell relation ends at $L$, so it sees either $LL$ or $RL$. This gives a transversal.

Now suppose there is at least one single-cell relation. Consider the gaps between consecutive single-cell relations, cyclically. If each contains a matching, start each gap in state $L$, finish in state $R$ and switch on every matching. For an odd number of matchings simply keep the state constant elsewhere. For an even number, insert one extra $RL$ switch on a three-cell relation between the first two matchings. Such a relation exists because the matchings are not consecutive, and the first matching leaves us in state $R$. Every three-cell relation permits both constant states and the transition $RL$. We would obtain a transversal.

Consequently some gap has no matching. Its interior has only three-cell relations, since strict preferences already excluded complete relations. A three-cell relation forbids $LR$, so one cannot get from $L$ to $R$ across this gap. If the gap is empty the shared class would have to take both states at once. If its bounding single-cell relations are distinct, relax them to force only the two inward states $L$ and $R$, and make all other relations outside the gap complete. Crossing the gap is still impossible. Both exterior endpoints are now unrestricted. One of their classes can be reduced to a singleton without changing the relaxed densities, even if the two exterior endpoints coincide.

Only one case remains. The sole single-cell relation goes from class $q$ to class one, and all other relations have three allowed cells. Let $x_i$ be the mass of $R$ in class $i$. At the starting point $0<x_i<1$ because both points have positive mass. Thus the missing densities $a_i=(1-x_i)x_{i+1}$ for $i<q$ are positive. Keep them fixed. Put $y=1-x_1$ and vary $y$ using
\[
 x_2=a_1/y,\qquad x_{i+1}=a_i/(1-x_i)\quad(2\le i<q).
\]
Each $x_i$ for $i\ge2$ decreases strictly as $y$ increases, so the feasible interval extends to $y=1$. As $y$ decreases, feasibility gives $y\ge a_1>0$ and $x_i\le1-a_i$ for $i<q$ because $x_{i+1}\le1$. Hence no denominator can vanish at the lower endpoint. If $x_q<1$ there, continuity would allow a further decrease. Thus $x_q=1$ at the lower endpoint. On this interval $g_i=yx_i$ is convex for $i\ge2$. The first is constant and
\[
 g_{i+1}=a_i\,y^2/(y-g_i).
\]
The function $y^2/z$ is jointly convex for $z>0$ and decreases in $z$. If $g_i$ is convex, then $y-g_i(y)=y(1-x_i)$ is positive and concave for $i<q$. Applying monotonicity in the second variable and then joint convexity gives the convexity of $g_{i+1}$. Now $g_q(y)=x_q(1-x_1)$ is exactly the allowed density on the last pair. It attains a maximum at an endpoint of the interval. There $x_1=0$ or $x_q=1$. Dropping the zero-weight point creates a singleton class without increasing the support or decreasing any density.
\end{proof}

\section*{Acknowledgements}
ChatGPT and Codex assisted with proof development, writing and checks. Antigravity provided editorial feedback and assisted with reviewing the arguments. No computer calculation is required for the proofs.

\end{document}